\documentclass[11pt,letterpaper]{amsart}
\usepackage[matrix,arrow,tips,curve]{xy}
\usepackage[utf8]{inputenc}
\usepackage[T1]{fontenc}

\usepackage{color}
 
\numberwithin{equation}{section}

 \usepackage{color}
 \usepackage{cases}
 \usepackage{amsmath}
 \usepackage{amssymb}
\usepackage[T1]{fontenc}
\usepackage{verbatim}
\usepackage{graphicx} 
\usepackage{footmisc}
\usepackage{enumerate}

\def\M{\mathcal{M}}
\def\N{\mathcal{N}}

\def\R{\mathcal{R}}

\def\PP{\mathbb{P}}

\def\Pic{\operatorname{Pic}}
\def\Hom{\operatorname{Hom}}

\def\coker{\operatorname{Coker}}

\def\oc2{\mathcal{O}_{C_2}}
 \newcommand\oo{\mathcal O}

\newtheorem{thm}{Theorem}[section]
\newtheorem*{thm*}{Theorem}
\newtheorem{cor}[thm]{Corollary}
\newtheorem{lem}[thm]{Lemma}
\newtheorem{prop}[thm]{Proposition}

\newtheorem{question}[thm]{Question}
\newtheorem{MO}{MO}
          \newtheorem{SO}[MO]{SO}
          \newtheorem{IO}[MO]{IO}
         \newtheorem*{MO 10}{MO 10}
         \newtheorem*{SO 10}{MO 10}
          \newtheorem{main}{Main Objective}
         \newtheorem{secondary}[main]{Secondary Objective}
         \newtheorem{midstep}[main]{Intermediate Objective}

\theoremstyle{definition}
\newtheorem{df}{Definition}
\newtheorem{rem}{Remark}

\newtheorem{ex}{Example}

\newcommand{\be}{\begin{equation}}
\newcommand{\ee}{\end{equation}}

\begin{document}

\title {Embedded multiple curves and the integrability of ribbons}

\author{Enrico Arbarello}
\address{Enrico Arbarello: Accademia dei Lincei}
 \email{{\tt enrico.arbarello@gmail.com}}

\author{Andrea Bruno}
\address{Andrea Bruno: Dipartimento di Matematica e Fisica, Universit\`a Roma Tre
\hfill \newline\texttt{}  \indent Largo San Leonardo Murialdo 1-00146 Roma, Italy} \hfill \newline\texttt{}
 \email{{\tt andrea.bruno@uniroma3.it}}

\author{Margherita Lelli-Chiesa}
\address{Margherita Lelli-Chiesa: Dipartimento di Matematica e Fisica, Universit\`a\hfill \newline\texttt{}  \indent Roma Tre, Largo San Leonardo Murialdo 1-00146 Roma, Italy} \hfill \newline\texttt{}
 \email{{\tt margherita.lellichiesa@uniroma3.it}}

\begin{abstract}
This paper studies embedded ribbons $C_2\subset \PP^r$ over a smooth projective curve $C\subset\PP^r$ with prescribed conormal bundle $L$ as first-order approximations to surfaces containing $C$. We introduce a notion of integrability for such ribbons and develop an inductive method for extending an embedded ribbon to compatible primitive multiple curves of arbitrary multiplicity. This construction produces a formal surface, and we give conditions under which it is realized by an actual surface in $\PP^r$, obtained as the scheme-theoretic base locus of a linear system of quadrics.

\noindent
As an application, we give a short proof of Wahl's extendability theorem that avoids the deformation theory of the cone. More precisely, we show that a canonical curve $C\subset\PP^{g-1}$ of Clifford index at least $2$, satisfying
\[
H^1(\PP^{g-1},I_C^2(k))=0 \qquad\text{for all } k\geq3,
\]
is extendable if its Wahl map is not surjective. We also study ribbons over Prym-canonical curves with conormal bundle $\omega_C^\vee$. We exhibit examples arising from abelian and Nikulin surfaces, for which the Prym--Gaussian map is not surjective, and show that the corresponding ribbons display different integrability properties.
\end{abstract}

\maketitle
\section{Introduction}
In his  seminal work \cite{W1}, Wahl related the deformation theory of the cone $X_C\subset \PP^g$ over a canonical curve $C\subset \PP^{g-1}$ of genus $g\geq 2$  to the first Gaussian map of the canonical line bundle $$\nu_{\omega_C}:\wedge^2H^0(C,\omega_C)\to H^0(C,\omega_C^{\otimes 3}),$$ that is locally defined as $\nu_{\omega_C}(f\wedge g):=fdg-gdf$, and is also known as the {\em Wahl map}. He showed that if $C$ is the hyperplane section of a $K3$ surface, then $\nu_{\omega_C}$ is not surjective; a beautiful alternative geometric proof of this result was later provided by Beauville and M\'erindol \cite{BM}. Other examples of curves with non-surjective Wahl map include plane curves and certain Brill-Noether special curves. Wahl's result can be contrasted with Ciliberto-Harris-Miranda's theorem  \cite{CHM} establishing the surjectivity of the Wahl map for a general curve of genus $g$ if $g=10$ or $g\geq 12$ -- precisely the range where a general curve of genus $g$ does not lie on a $K3$ surface \cite{MM}. This led Wahl \cite{W3} to conjecture that a Brill-Noether-Petri general curve lies on a $K3$ surface if and only if its Wahl map is not surjective. We recall that the \emph{extendability problem} for a canonical curve $C\subset\PP^{g-1}$
asks whether $C$ occurs as a hyperplane section of a surface $Y\subset\PP^g$
that is not a cone over $C$. As a first step, Wahl reduced the extendability problem for a canonical curve of Clifford index at least $3$ and non-surjective Wahl map, to the vanishings $H^1(\PP^{g-1},I_C^2(k))=0$ for every $k\geq 3$, where $I_C$ denotes the ideal sheaf of $C$ in $\PP^{g-1}$. These vanishings were  proved almost twenty years later by Arbarello, Bruno, Sernesi \cite{ABS}, who thereby proved Wahl's conjecture in a slightly modified form that accounts for  the possibility that $C$ may lie on a singular limit of $K3$ surfaces. 

\vspace{0.2cm}\noindent 
The present work is motivated by a question related to, but more general than, the problem of extending an embedded curve $C\subset \PP^r$: 
 \begin{question}\label{domanda}
Given an embedding $C\subset \PP^r$ of a smooth curve into projective space and a line bundle $L\in\Pic(C)$, under what conditions does there exist a surface $S\subset \PP^r$ containing $C$ such that $N_{C/S}^\vee\simeq L$?
\end{question}
\vspace{0.2cm}\noindent
Note that, in this question, the surface $ S$ lies in the same projective space as $C$. If $C\subset \PP^r$ is extendable, in the sense that it is a hyperplane section of a surface $Y\subset \PP^{r+1}$ that is not a cone over $C$, then Question \ref{domanda} for $L=\mathcal O_C(-1)$ has a positive answer: one can take $S$ to be the image of $Y$ under the projection from a point outside $Y$ on the hyperplane containing $C$. 

\vspace{0.2cm}\noindent
A possible approach to Question \ref{domanda} is suggested by Voisin's illuminating paper \cite{V}. There, nonzero elements of the cokernel of the Wahl map $\nu_{\omega_C}$ are interpreted as non-splitting ribbons $C_2$ over the canonical curve $C\subset \PP^{g-1}$ with normal bundle $\omega_C$. Such a ribbon is, by definition, a scheme $C_2$ supported on $C$ such that $I_{C/C_2}^2=0$ and $I_{C/C_2}\simeq \omega_C^\vee$ and is called non-splitting if its does not admit a retraction onto $C$; it can be viewed as a first-order approximation to a surface containing $C$. This observation generalizes to any embedding $f:C\hookrightarrow  \PP^r$ (cf. Remark \ref{gome} and \cite[Prop. 2.1]{G}): extending $f$ to a closed immersion $f_2:C_2\hookrightarrow\PP^r$ of some ribbon $C_2$ over $C$ with prescribed conormal bundle $L\in \Pic(C)$ is equivalent to the existence of a nowhere vanishing section of $N_{C/\PP^r}\otimes L$. An analogue of Voisin's picture in the canonical case holds if one considers a Prym-canonical embedding $f:C\hookrightarrow  \PP^{g-2}$, defined by a complete linear system $|\omega_C\otimes \eta|$ with $\eta \in \Pic^0(C)$ a nontrivial $2$-torsion line bundle, and fixes $L=\omega_C^\vee$ as conormal bundle (cf. Proposition \ref{quadnorm}): in this case, global sections of $N_{C/\PP^{g-2}}\otimes\omega_C^\vee$ correspond to elements in the cokernel of the Prym-Gaussian map $$\nu_{\omega\otimes \eta}: \wedge^2H^0(C,\omega_C\otimes\eta)\to H^0(C,\omega_C^{\otimes 3}).$$ 

\vspace{0.2cm}\noindent
The existence of a ribbon $C_2\subset \PP^r$ is a necessary condition for  the existence of a surface $S\subset \PP^r$ as in Question \ref{domanda}: if $C$ is a Cartier divisor on $S$, its first infinitesimal neighbourhood $2C$ in $S\subset \PP^r$ is an embedded ribbon. Conversely, starting from an embedded ribbon $C_2\subset \PP^r$, we seek conditions ensuring that there exists a $2$-dimensional subscheme $S\subset\PP^r$ containing $C_2$ such that $C_2$ is the scheme-theoretic intersection of $S$ with a quadric $Q\subset\PP^r$. In this case, we say that $C_2$ is {\em integrable} (cf. Definition \ref{integrable}).

\vspace{0.2cm}\noindent
We therefore seek higher-order approximations to such a surface. More precisely, we look for primitive multiple curves of any multiplicity $n\geq 3$ supported on $C$ -- that is,  nonreduced schemes that are locally isomorphic to the $n$-fold thickening of $C$ in a smooth surface -- together with compatible closed immersions $f_n:C_n\hookrightarrow \PP^r$ extending $f$ and $f_2$. Proposition \ref{ideal} gives necessary and sufficient conditions for constructing $f_n$, once $f_{n-1}$ is given. A compatible sequence $(C_n,f_n)$ defines a formal surface $\hat S$ together with a formal closed immersion in $\PP^r$. One way to obtain an actual surface is to realize it as the scheme-theoretic base locus of a linear system of quadrics, as in Theorem \ref{int}. The assumptions of that theorem imply that the linear systems $|I_{C_n}(2)|$ of quadrics containing $C_n$ coincide for all $n\geq 3$, that the subspace $|I_{C_3}(2)|\subset |I_{C_2}(2)|$ has codimension $1$, and that the ideal of $C_2$ in $\PP^r$ is cut out by quadrics. It follows that the base locus of quadrics containing $C_3$ is a $2$-dimensional scheme, as desired. 

\vspace{0.2cm}\noindent
Section \ref{due} is devoted to multiple curves and the integrability of ribbons. As an application of our methods, in Section \ref{tre} we give an alternative short proof of Wahl's theorem \cite[Thm. 7.1]{W3}, avoiding the deformation theory of the cone. More precisely, we prove the following result. 
\begin{thm}\label{wahl}
Let $C\subset \PP^{g-1}$ be a canonical curve of Clifford index \mbox{$\mathrm{Cliff}(C)\geq 2$}, and assume that the ideal $I_C$ of $C$ in $\PP^{g-1}$ satisfies 
\begin{equation}\label{eqideal}H^1(\PP^{g-1}, I_C^2(k))=0,\,\,\,\,\forall k\geq 3.\end{equation}
Then, if $\nu_{\omega_C}$ is not surjective, the canonical curve $C\subset \PP^{g-1}$ is extendable.
\end{thm}
\vspace{0.2cm}\noindent
Wahl's assumption $\mathrm{Cliff}(C)\geq 3$ is slightly weakened to $\mathrm{Cliff}(C)\geq 2$. By \cite[Thm. 5.6 and Prop. 1.2]{W3}, however, a tetragonal curve satisfies the vanishing \eqref{eqideal} only when $g\in \{5,6,7\}$, whereas smooth plane sextics do not satisfy it. Thus, the additional cases covered by our theorem are curves of gonality $4$ and genus $5$, $6$, or $7$. Let $C_2\subset \mathbb P^{g-1}$ be a ribbon over the canonical curve $C\subset\PP^{g-1}$ corresponding to an element in the cokernel of the Wahl map $\nu_{\omega_C}$. By Proposition \ref{ideal}, the vanishings \eqref{eqideal} imply the existence of a compatible sequence of embedded multiple curves $$C\subset C_2\subset\ldots\subset C_n\subset\ldots\subset \PP^{g-1}.$$ 
Using the fact that the conormal bundle of $C$ in $C_2$ is $\omega_C^\vee\simeq \mathcal O_C(-1)$, one easily verifies that the curves $C_n\subset\PP^{g-1}$ for $n\geq 2$ are not linearly normal and that their complete linear systems $|\mathcal O_{C_n}(1)|$ give embeddings in $\mathbb P^g$ for which $C$ is a hyperplane section. We then apply Theorem \ref{int} to obtain a surface in $\mathbb P^g$. The only hypothesis requiring verification is that the ideal of $C_2$ in $\PP^g$ is generated by quadrics; Proposition \ref{N1} establishes this using the assumption $\mathrm{Cliff}(C)\geq 2$.

\vspace{0.2cm}\noindent
In Section \ref{quattro}, we approach Question \ref{domanda} for Prym-canonical curves $C\subset \PP^{g-2}=\PP(H^0(C,\omega_C\otimes \eta)^\vee)$ (cf. Examples \ref{abelian} and \ref{nikulin}). We first exhibit two classes of such curves that lie on smooth surfaces in $\PP^{g-2}$: abelian surfaces and Nikulin surfaces. In both cases, the Prym-Gaussian map \(\nu_{\omega_C\otimes\eta}\) is not surjective (cf. Theorem \ref{abenik}). In the abelian case, the ribbon $C_2:=2C\subset S\subset\PP^{g-2}$ is the scheme-theoretic intersection of $S$ with a quadric, and hence is integrable in the sense of Definition \ref{integrable}. By contrast, in the Nikulin case, every quadric containing the ribbon contains the surface $S$ itself. Thus the ribbon is not cut out by quadrics and is not integrable. Consequently, Theorem \ref{int} does not apply in this case.

\vspace{0.2cm}\noindent
In a forthcoming paper, we plan to study the integrability of ribbons over Prym-canonical curves with conormal bundle $\omega_C^\vee$. By Proposition \ref{quadnorm}, such ribbons are associated with elements of the cokernel of the Prym-Gaussian map. 

\vskip 5pt

\noindent {\small{{\bf Acknowledgments:} The second and third named authors were partially supported by PRIN2022 “Moduli spaces and Birational Geometry” and by the INdAM research group GNSAGA.}}

\section{Primitive multiple curves and integration of ribbons}\label{due}
\begin{df}
A {\em primitive multiple curve of multiplicity $n$} over a smooth irreducible curve $C$ is a Cohen-Macaulay scheme $C_n$  such that
\begin{enumerate}
\item[(i)] $C_n$ can be locally embedded in a smooth surface;
\item[(ii)] the reduced subscheme of $C_n$ is $(C_n)_{\textrm{red}}=C$;
\item[(iii)] the ideal $\mathcal N:=I_{C/C_n}$ of $C$ in $C_n$ satisfies $\mathcal N^n=0$ and $\mathcal N^{n+1}\neq 0$.
\end{enumerate}
A multiple curve $C_n$ is called {\em split} if it admits a retraction to its reduced subcurve.

\vspace{0.2cm}\noindent
A multiple curve $C_2$ of multiplicity $2$ is called a {\em ribbon} over $C$.
\end{df}
\vspace{0.2cm}\noindent
Condition (i) means that locally $C_n$ looks like $\mathrm{Spec}\,\mathbb{C}[x,t]/(t^n)$ and is equivalent to the requirement that the conormal sheaf $L:=\mathcal N/\mathcal N^2$ is a line bundle on $C$(cf. \cite[Prop. 2.3.1]{D4}).

\vspace{0.2cm}\noindent
For every $1\leq k\leq n-1$, we denote  by $C_k$ the subscheme of $C_n$ defined by the ideal $I_{C_k/C_n}:=\mathcal N^k$; it follows that  $I_{C/C_k}=\mathcal N/\mathcal N^k$ and thus $C_k$ is a primitive multiple curve of multiplicity $k$ over $C$ with conormal bundle $L$ and there is a filtration
$$
C=C_1\subset C_2\subset C_3\subset\ldots\subset C_{n-1}\subset C_n.$$
The condition $\mathcal N^n=0$ implies that $\mathcal N^k$ is an $\mathcal O_{C_{n-k}}$-module; indeed, $\mathcal N^k|_{C_{n-k}}\simeq \mathcal N^k/(\N^k\N^{n-k})=\N^k$. Locally, $\mathcal N^k_P\simeq (t^k)/(t^n)$ and thus multiplication by $t^k$ gives an isomorphism of $\mathcal O_{C_{n-k},P}$-modules between $\mathcal O_{C_{n-k},P}$ and $\mathcal N^k_P$, showing that $\mathcal N^k$ is a line bundle on $C_{n-k}$. 
Furthermore, one obtains 
\begin{equation}\label{base}
I_{C_k/C_{k+1}}\simeq \mathcal N^k/\mathcal N^{k+1}\simeq L^{\otimes k},
\end{equation}
where the last isomorphism can be proved by induction on $k$. Indeed, it tri\-vially holds for $k=1$ and, for $k>1$, one can apply the inductive hypothesis having defined a homomorphism
$$
n_k:\frac{\N^{k-1}}{\N^k}\otimes\frac{\N}{\N^2}\longrightarrow \frac{\N^k}{\N^{k+1}},
$$ setting $n_k(\overline{ a},\overline{ b}):=\overline{ab}$; then, $n_k$ is clearly well-defined and is thus an isomorphism, as can be easily checked locally.

\vspace{0.2cm}\noindent
Analogously, for every $k<h$ the sheaf $I_{C_k/C_{h}}\simeq \mathcal N^k/\mathcal N^{h}$ is a line bundle on $C_{h-k}$. For every $l\geq 1$, we will use the following notation:
\begin{equation}\label{notation}
\mathcal O_{C_{k-1}}(-lC):=(I_{C/C_k})^{\otimes l}=(\mathcal N/\mathcal N^k)^{\otimes l}.
\end{equation}
The notation $\mathcal O_{C_{k-1}}(-C):=I_{C/C_k}$ reminds us that $I_{C/C_{k}}$ as a $\mathcal O_{C_{k-1}}$-module is a line bundle and that, when an ambient surface $S$ exists, then $I_{C/C_k}=\mathcal O_S(-C)|_{C_{k-1}}$ (as $\mathcal O_{C_{k-1}}$-modules).

\vspace{0.2cm}\noindent
The arithmetic genus of $C_n$ is 
$$
p_a(C_n):=1-\chi(\oo_{C_n})= 1-\chi(\oo_C)-\sum_{i=1}^{n-1}\chi(L^{\otimes i})=n(g-1)+1-\deg L\frac{n(n-1)}{2},
$$
and the dualizing sheaf $\omega_{C_n}$ on $C_n$ is a line bundle of degree 
\begin{equation}\label{candeg}
\deg \omega_{C_n}=2p_a(C_n)-2=n\left(2g-2-\deg L(n-1)\right).
\end{equation}

\begin{lem}
Let $C_n\subset \PP^r$ be an embedded primitive multiple curve over $C$ with conormal bundle $L$. Denoting by $I_{C_k}$ the ideal of $C_k$ in $\PP^r$ for every $1\leq k\leq n$ and using notation \eqref{notation}, the following isomorphisms hold for every $2\leq k\leq n$:
\begin{equation}\label{utile1}
\frac{I_CI_{C_{k-1}}}{I_C I_{C_k}}\simeq L^{\otimes k},
\end{equation}
\begin{equation}\label{utile}
\frac{I_C^2}{I_C I_{C_k}}\simeq O_{C_{k-1}}(-2C),
\end{equation}
\begin{equation}\label{utile2}
\frac{I_{C_{k}}}{I_C I_{C_{k-1}}}\simeq \frac{I_{C_2}}{I_C^2}
\end{equation}
\end{lem}
\begin{proof}
The isomorphism \eqref{utile1} for $k=2$ follows from \cite[Lem. 4.2]{GGP} and we thus proceed by induction on $k$ to prove it in general. We first recall that $\frac{I_{C_{h}}}{I_{C_{h+1}}}$ is supported on $C$ for all $h\geq 1$ and this is equivalent to saying that $$I_C I_{C_{h}}\subset I_{C_{h+1}}.$$ These inclusions provide well-defined homomorphisms
$$
r_k: \frac{I_CI_{C_{k-1}}}{I_C I_{C_k}} \longrightarrow \frac{I_{C_k}}{I_{C_{k+1}}}
$$
sending the class modulo $I_C I_{C_k}$ of a product $ab$ with $a\in I_C$ and $b\in I_{C_k-1}$ to the class  modulo $I_{C_{k+1}}$ of $ab\in I_{C_k}$. The fact that $r_k$ is an isomorphism can be easily checked locally, where both the domain and the codomain are generated by $t^{k}$.

\vspace{0.2cm}\noindent
To prove \eqref{utile}, for $k\geq 2$ we define a map $$m_k: \frac{I_C}{I_{C_k}}\otimes \frac{I_C}{I_{C_k}}\longrightarrow \frac{I_C^2}{I_C I_{C_k}}$$ setting $m_k(\overline a\otimes \overline b)=\overline{ab}$. One can easily check that $m_k$ is well defined. Locally, the domain is generated by $\overline t\otimes \overline t$ and the codomain by $\overline{t^2}=m_k(\overline t\otimes \overline t)$; it follows that $m_k$ is an isomorphism.

\vspace{0.2cm}\noindent
Isomorphism \eqref{utile2} is trivial for $k=2$  and we thus prove it inductively by looking at the following commutative diagram:
\begin{equation}\label{tin1}
\xymatrix{
0\ar[r]&I_CI_{C_{k-1}}\ar[r]\ar[d]&I_CI_{C_{k-2}}\ar[r]\ar[d]&\frac{I_CI_{C_{k-2}}}{I_CI_{C_{k-1}}}\ar[r]\ar^{r_{k-1}}[d]&0\\
0\ar[r]&I_{C_k}\ar[r]&I_{C_{k-1}}\ar[r]&\frac{I_{C_{k-1}}}{I_{C_k}}\ar[r]&0.\\
}
\end{equation}
Having already proven that $r_{k-1}$ is an isomorphism, the Snake Lemma yields the desired isomorphism $\frac{I_{C_k}}{I_CI_{C_{k-1}}}\simeq \frac{I_{C_{k-1}}}{I_CI_{C_{k-2}}}$.
\end{proof}

\begin{prop}\label{ideal}
Let $C_n$ be a primitive multiple curve over $C$ of multiplicity $n\geq 2$ with conormal bundle $L$ and let $f_n:C_n\hookrightarrow \PP^r$ be a closed immersion of $C_n$ in some projective space. Then, the following four conditions are equivalent:
\begin{itemize}
\item[(a)] there exists a primitive multiple curve $C_{n+1}$ of multiplicity $n+1$ over $C$ with conormal bundle $L$ that contains $C_n$ and admits a closed immersion $f_{n+1}:C_{n+1}\hookrightarrow \PP^r$ extending $f_n$;
\item[(b)] there exists a splitting of the short exact sequence 
\begin{equation}\label{splittingn-1}
0\longrightarrow \frac{I_{C}I_{C_{n-1}}}{I_CI_{C_{n}}}\stackrel{j}{\longrightarrow} \frac{I_{C_{n}}}{I_CI_{C_{n}}}\longrightarrow \frac{I_{C_{n}}}{I_CI_{C_{n-1}}}\longrightarrow 0,
\end{equation} where $\frac{I_{C_{n}}}{I_CI_{C_{n}}}=N_{C_n/\mathbb P^r}^\vee|_C$;
\item[(c)] there exists a surjective homomorphism $\alpha_n:I_{C_n}\to L^{\otimes n}$;
\item[(d)] there exists a surjective homomorphism $\beta_n:I_{C}\to \mathbb L_n$, where $\mathbb L_n$ is some line bundle on $C_n$ whose restriction to $C_{n-1}$ is $\mathcal\oo_{C_{n-1}}(-C)$.
\end{itemize}
\end{prop}
\begin{proof}
Any extension $C_n\subset C_{n+1}\subset \PP^r$ as in (a) provides (via the inclusions $I_CI_{C_n}\subset I_{C_{n+1}}\subset I_{C_n}$) the horizontal short exact sequence of the following diagram (the vertical one being \eqref{splittingn-1}):
\begin{equation}\label{splitto}
\xymatrix{
&&0\ar[d]&&\\
&&\frac{I_{C}I_{C_{n-1}}}{I_CI_{C_{n}}}\ar[d]&&\\
0\ar[r]& \frac{I_{C_{n+1}}}{I_CI_{C_{n}}}\ar[r]^{i}& \frac{I_{C_n}}{I_CI_{C_{n}}}\ar[r]^{q}\ar[d]^p&  L^{\otimes n}\ar[r]&0.\\
&&\frac{I_{C_{n}}}{I_CI_{C_{n-1}}}\ar[d]&&\\
&&0&&
}
\end{equation}
Since the composition $p\circ i$ coincides with the isomorphism constructed in the proof of \eqref{utile2} using diagram \eqref{tin1}, we conclude that $q$ provides a splitting of the vertical short exact sequence, that is, (a) implies (b).

\vspace{0.2cm}\noindent
To show that (a) implies (d), it is enough to notice that any extension $C_n\subset C_{n+1}\subset \PP^r$ as in (a) provides a short exact sequence 
$$
0\longrightarrow I_{C_{n+1}}\longrightarrow I_C\stackrel{\beta_n}{\longrightarrow} \frac{I_C}{I_{C_{n+1}}}\longrightarrow 0,$$
and that $\frac{I_C}{I_{C_{n+1}}}$ is a line bundle on $C_n$ whose restriction to $C_{n-1}$ is $\frac{I_C}{I_{C_{n}}}=\mathcal O_{C_{n-1}}(-C)$.

\vspace{0.2cm}\noindent
We now prove that (b) implies (c). Given a splitting of \eqref{splittingn-1} as the horizontal exact sequence in \eqref{splitto}, it is enough to define $\alpha_n:I_{C_n}\to L^{\otimes n}$ as the composition of $q$ with the canonical projection $\pi: I_{C_n}\to \frac{I_{C_n}}{I_CI_{C_n}}$. 

\vspace{0.2cm}\noindent
We show that (d) implies (c). Given a surjective homorphism $\beta_n:I_{C}\to \mathbb L_n$, compose it with the restriction map $\mathbb L_n\to \oo_{C_{n-1}}(-C)$, whose kernel is 
$$\mathbb L_n\otimes_{\mathcal O_{C_n}} I_{C_{n-1}/C_n}\simeq (\mathbb L_n\otimes _{\mathcal O_{C_n}}\mathcal O_C)\otimes_{\mathcal{O}_C}I_{C_{n-1}/C_n}\simeq L\otimes_{\mathcal O_C}L^{\otimes n-1}\simeq L^{\otimes n}.$$
Denoting by $J_\beta$ the kernel of $\beta_n$, the Snake Lemma gives the following commutative diagram:
$$
\xymatrix{
&&&0\ar[d]&\\
&0\ar[d]&0\ar[d]&L^{\otimes n}\ar[d]&\\
0\ar[r]&J_{\beta}\ar[r]\ar[d]&I_C\ar[r]^{\beta_n}\ar@{=}[d]&\mathbb L_n\ar[r]\ar[d]&0\\
0\ar[r]&I_{C_n}\ar[r]\ar[d]^{\alpha_n}&I_C\ar[r]&\oo_{C_{n-1}}(-C)\ar[r]\ar[d]&0,\\
&L^{\otimes n}\ar[d]&&0&\\
&0&&&
}
$$
that defines $\alpha_n$ as in (c).

\vspace{0.2cm}\noindent
To conclude that all conditions are equivalent, it is enough to prove that (c) implies (a). The kernel $J_\alpha$ of a homorphism $\alpha_n$ as in (c) is the ideal sheaf of a subscheme $X_{\alpha}\subset \PP^r$  containing $C_n$. Since $I_{C_n/X_{\alpha}}=I_C/J_{\alpha}= L^{\otimes n}$ is a line bundle on $C$, then the reduced subscheme of $X_\alpha$ is $C$. To prove that $X_\alpha$ is a primitive multiple curve of multiplicity $n+1$ we need to show that $(I_{C/X_{\alpha}})^{n+1}=(I_{C}/J_\alpha)^{n+1}=0$, or equivalently, $(I_C)^{n+1}\subset J_{\alpha}$. Since $I_{C_n}/J_\alpha$ is supported on $C$, then $I_CI_{C_n}\subset J_{\alpha}$. Furthermore, we have $(I_C)^{n}\subset I_{C_n}$ because $C_n$ has multiplicity $n$ and thus we get $I_C^{n+1}\subset I_CI_{C_n} \subset J_{\alpha}$; this concludes the proof.
\end{proof}

\begin{rem}
The middle term in the horizontal sequence \eqref{splittingn-1} is the restriction to $C$ of the conormal bundle of $C_n$ in $\mathbb P^r$. It measures all first order normal directions to $C_n$ inside $\mathbb P^r$ along $C$.

\end{rem}
\begin{rem}\label{gome}
In the case $n=1$, one can prove an analogue of Proposition \ref{ideal} only stating that (a) and (c) are equivalent: this is the content of \cite[Prop. 2.1]{G}, which asserts that, once an embedding $f:C\hookrightarrow  \PP^r$ is fixed, giving a ribbon $C_2$ over $C$ with conormal bundle $L$ together with a closed immersion $f_2:C_2\to\PP^r$ that extends $f$, is equivalent to giving a nowhere vanishing section in $H^0(N_{C/\PP^r}\otimes L)$. 
\end{rem}

\begin{ex}\label{canonical}
Let us focus on the case where $L=\omega_C^\vee$ and $\mathcal O_C(1)=\omega_C\otimes \eta$ for some $\eta\in \Pic^0(C)$ satisfying $\eta^{\otimes 2}\simeq \mathcal O_C$. We recall that isomorphism classes of non-split ribbons over $C$ with conormal bundle $\omega_C^\vee$ are parametrized by \mbox{$\PP(\mathrm{Ext}^1(\omega_C,\omega_C^\vee))$} \cite[Thm. 1.2]{BE}. Consider the short exact sequence:
$$
0\longrightarrow N_{C/\PP^r}^\vee \otimes \omega_C^{\otimes 2}\longrightarrow  \Omega^1_{\PP^r}|_C\otimes \omega_C^{\otimes 2}  \stackrel{\psi}{\longrightarrow}   \omega_C^{\otimes 3}  \longrightarrow 0.$$
By restricting the dual of the Euler sequence on $\PP^r$ to $C$ and tensoring it with $\oo_C(2)$, one identifies $H^0(C,\Omega^1_{\PP^r}|_C\otimes \omega_C^{\otimes 2})$ with the kernel of the multiplication map $$\mu_{\omega_C\otimes \eta}:H^0(C,\omega_C \otimes \eta)\otimes H^0(C,\omega_C\otimes \eta)\to H^0(C,\omega_C^{\otimes 2}).$$ Moreover, since the space of quadrics containing $C$ is contained in the kernel of $$H^0(\psi): H^0(\Omega^1_{\PP^r}|_C\otimes \omega_C^{\otimes 2})\longrightarrow   H^0(\omega_C^{\otimes 3}),$$ the map $H^0(\psi)$ has the same cokernel as its restriction to $\wedge^2H^0(C,\omega_C\otimes \eta)$. As this restriction coincides with the Gaussian map $\nu_{\omega_C\otimes \eta}$, we obtain the following short exact sequence:
\begin{equation}\label{capita1}
0\longrightarrow \mathrm{Coker}\, \nu_{\omega_C\otimes \eta}\longrightarrow H^1(N_{C/\PP^r}^\vee \otimes \omega_C^{\otimes 2})\longrightarrow  H^1(\Omega^1_{\PP^r}|_C\otimes \omega_C^{\otimes 2} )  \longrightarrow 0,\end{equation}
and its Serre dual:
\begin{equation}\label{capita}
0\longrightarrow H^0(T_{\PP^r}|_C\otimes \omega_C^{\vee} ) \longrightarrow H^0(N_{C/\PP^r} \otimes \omega_C^{\vee}) \stackrel{q}{\longrightarrow}     (\mathrm{Coker}\, \nu_{\omega_C\otimes \eta})^\vee \longrightarrow 0.
\end{equation}

\vspace{0.2cm}\noindent
In the case $\eta\simeq \mathcal O_C$, so that $f:C\hookrightarrow  \PP^r=\PP^{g-1}$ is the canonical embedding, the bundle $T_{\PP^{g-1}}|_C\otimes \omega_C^\vee$ is globally generated by the Euler sequence; hence, the same holds for $N_{C/\PP^{g-1}}\otimes \omega_C^\vee$. Whence, a general section in $H^0(N_{C/\PP^{g-1}} \otimes \omega_C^{\vee})$ vanishes nowhere and, by Remark \ref{gome}, provides a closed immersion $f_2$ as in Proposition \ref{ideal} (a). 

\vspace{0.2cm}\noindent
The space $H^0(T_{\PP^{g-1}}|_C\otimes \omega_C^\vee)\simeq H^0(\omega_C)^\vee$ appearing in \eqref{capita} can be identified with the tangent space at the identity of the group of projectivities of $\PP^{g-1}$ fixing a hyperplane. On the other hand, $(\mathrm{Coker}\, \nu_{\omega_C\otimes \eta})^\vee\subset H^0(\omega_C^{\otimes 3})^\vee=\mathrm{Ext}^1(\omega_C,\omega_C^\vee)$ parametrizes isomorphism classes of non-split ribbons $C_2$ admitting a morphism $f_2$ in $\PP^{g-1}$ extending $f$. In particular, the map $q$ sends a section in $H^0(N_{C/\PP^{g-1}} \otimes \omega_C^{\vee})$, corresponding to an extension $f_2:C_2\to \PP^{g-1}$ of $f$, to the isomorphism class of the ribbon $C_2$. 
 \end{ex}
\begin{rem}\label{keyrem}
Given a homomorphism $\beta_n:I_C\to \mathbb L_n$ as in Proposition \ref{ideal}(d), to check its surjectivity one can apply \cite[Prop. 3.1.9.]{D2} ensuring that $\beta_n$ is surjective if and only if its restriction $\beta_C:\frac{I_C}{I_C^2}\to L$ is. Note that $\beta_C$ defines a global section $s$ of $N_{C/\mathbb P^r}(L)$, and $\beta_C$ is onto if and only if $s$ does not vanish anywhere. By Remark \ref{gome}, the existence of such a nowhere vanishing section $s$ is equivalent to the existence of a ribbon $C_2$ over $C$ with conormal bundle $L$ together with a closed immersion $f_2:C_2\to\PP^r$ that extends $f$. Therefore, in Proposition \ref{ideal} condition (d), one can remove the surjectivety assumption on $\beta_n$ since it comes for free from the existence of $f_2$. 
\end{rem}

\begin{df}\label{integrable}
An embedded ribbon $C_2\subset \mathbb P^r$ over a smooth curve $C$ with conormal bundle $L$ is called {\em integrable} if there exists a $2$-dimensional scheme $S\subset \PP^r$ and a quadric $Q\in |\oo_{\PP^r}(2)|$ such that $S\cap Q=C_2$.
\end{df}
\begin{rem}\label{singularities}
In the above definition we do not require $S$ to be smooth or irreducible. Regarding irreducibility, the condition $S\cap Q=C_2$ implies that every $2$-dimensional component of $S$ contains $C$, as its intersection with $Q$ is supported on it. Furthermore, since $C_2 \in |\oo_S(2)|$ is a Cartier divisor, $S$ has at most double points (that is, points of multiplicity $2$) along $C$. In particular, since $C_2$ is ample, then any $1$-dimensional component of $\mathrm{Sing}(S)$ meets $C_2$; hence, the only possible singularities of $S$ in codimension $1$ are double curves. 
\end{rem}
\begin{thm}\label{int}
Let $C_2\subset \mathbb P^r$ be an embedded ribbon over a smooth curve $C$ with conormal bundle $L$. Assume that:
\begin{enumerate}[(i)] 
\item $L^{\otimes (-2)}\simeq \oo_C(2)$;
\item the ideal $I_{C_2}$ of $C_2$ in $\PP^r$ is generated by quadrics;
\item for every $n\geq 3$ there exists a curve $C_n\subset \PP^r$ of multiplicity $n$ extending $C_2$.
\end{enumerate}
Then, the ribbon $C_2$ is integrable.
\end{thm}
\begin{proof}
For every $n\geq 2$ we consider the short exact sequence
\begin{equation}\label{quadrics}
0\longrightarrow I_{C_{n+1}}(2)\longrightarrow I_{C_n}(2)\longrightarrow  \oo_C(2)\otimes L^{\otimes n}\longrightarrow0.
\end{equation}
Assumption (i) and (ii) imply that for $n=2$ the sequence \eqref{quadrics} is exact on the global sections and $|I_{C_3}(2)|$ has codimension $1$ in $|I_{C_2}(2)|$. Again (i) implies that $|I_{C_n}(2)|=|I_{C_3}(2)|$ for every $n\geq 3$ and thus the base locus of the linear systems $|I_{C_3}(2)|$ is a scheme $X$ of dimension $\geq 2$. However, since $|I_{C_3}(2)|\subset |I_{C_2}(2)|$ has codimension $1$ and $C_2$ is cut out by quadrics, there exists a quadric $Q$ such that $X\cap Q=C_2$. This forces $X$ to be $2$-dimensional. 
\end{proof}

\section{Integration of ribbons over canonical curves}\label{tre}
In this section we will prove Theorem \ref{wahl}, thus providing an alternative proof of \cite[Thm. 7.1]{W3} by Wahl. 

\vspace{0.2cm}\noindent
We will make use of the following result:
\begin{lem}
Let $C_n\subset \PP^{g-1}$ be an embedded multiple curve of multiplicity $n$ over a canonical curve $C\subset \PP^{g-1}$ with conormal bundle $\omega_C^\vee$ and assume that 
\begin{equation}\label{hp1}
I_{C/C_n}\simeq \oo_{C_{n-1}}(-1).
\end{equation} Then for every $1\leq k\leq n$ one has the following expression for the canonical line bundle of $C_k$:
\begin{equation}\label{assemblea}
\omega_{C_k}\simeq \mathcal O_{C_k}(k).
\end{equation}
\end{lem}
\begin{proof}
We proceed by induction on $k$. The case $k=1$ coincides with our assumption that the embedding $C\subset \PP^{g-1}$ is canonical. Assuming \eqref{assemblea} true for $C_{k-1}$, from \eqref{hp1} we obtain 
\begin{equation}\label{oki}
I_{C/C_k}(k)\simeq \oo_{C_{k-1}}(k-1)\simeq \omega_{C_{k-1}}.
\end{equation}  
Since the canonical curve $C\subset \PP^{g-1}$ is projectively normal, the following short exact sequence
$$0\longrightarrow I_{C/C_k}(k)\longrightarrow \oo_{C_k}(k)\longrightarrow \oo_C(k)\longrightarrow0$$ 
is exact on the global sections and thus, by \eqref{oki}, we obtain $h^1(\oo_{C_k}(k))\neq 0$. However, $\oo_{C_k}(k)$ and $\omega_{C_k}$ have the same degree (cf. \eqref{candeg}) and thus they must be isomorphic.
\end{proof}
\begin{proof}[Proof of Theorem \ref{wahl}]
Assume that the Wahl map $\nu_{\omega_C}$ is not surjective, so that there is a ribbon $C_2$ over $C$  with conormal bundle $\omega_C^\vee$ and a closed immersion $f_2:C_2\to \PP^{g-1}$ that extends the canonical embedding of $C$ (cf. Example \ref{canonical}). By induction on $n\geq 2$, we will prove that for any $n$ there is a multiple curve $C_n\subset \PP^{g-1}$ of multiplicity $n$ extending $C_2\subset \PP^{g-1}$ such that 
\begin{equation}\label{hyperplane}
I_{C/C_n}\simeq \oo_{C_{n-1}}(-1).
\end{equation} 
By Proposition \ref{ideal}, assuming the existence of $C_{n}\subset \PP^{g-1}$ such that $I_{C/C_{n}}\simeq \oo_{C_{n-1}}(-1)$ if $n\geq 2$, to obtain $C_{n+1}\subset \PP^{g-1}$ its is enough to prove the existence of a homomorphism $\beta_n:I_C\to \oo_{C_{n}}(-1)$ which will be automatically surjective by Remark \ref{keyrem}.
The existence of $\beta_n$ is equivalent to the non-vanishing of the following group: 
$$
\Hom\left( I_{C},\oo_{C_{n}}(-1)\right)\simeq \Hom\left(\frac{ I_{C}}{I_CI_{C_{n}}},\oo_{C_{n}}(-1)\right) \simeq H^1\left(C_{n}, \frac{I_{C}}{I_CI_{C_{n}}}(n+1)\right)^\vee,$$
where the second isomorphism follows from Serre duality along with \eqref{assemblea}.
 Since $h^i(\PP^{g-1},I_C(n+1))=0$ for $i\geq 1$ and $n\geq 1$, the existence of $\beta_n\in \Hom\left( I_{C},\oo_{C_{n}}(-1)\right)$ is then equivalent to the non-vanishing
\begin{equation}\label{goal1}
H^2(\PP^{g-1}, I_CI_{C_{n}}(n+1))\neq 0.
\end{equation}
Equations \eqref{utile} and \eqref{assemblea} yield
$$
\frac{I_C^2}{I_CI_{C_{n}}}(n+1)\simeq \oo_{C_{n-1}}(n-1)\simeq \omega_{C_{n-1}},
$$
and thus the assumption $h^1(I_C^2(k))=0$, for $k\geq 3$, implies that \eqref{goal1} is satisfied.

\vspace{0.2cm}\noindent
We have thus obtained an infinite sequence of embedded multiple curves$$C\subset C_2\subset \ldots\subset C_n\subset \ldots \subset \mathbb P^{g-1}.$$ From the short exact sequences
$$
0\longrightarrow \omega_C^{\otimes -(n-2)}\longrightarrow \oo_{C_n}(1)\longrightarrow \oo_{C_{n-1}}(1)\longrightarrow0
$$
 for every $n\geq 2$ one easily computes that $$h^0(C_n,\oo_{C_n}(1))=h^0(C_{2},\oo_{C_2}(1))=g+1,$$
so that the embedding $C_n\subset \mathbb{P}^{g-1}$ is not complete. By using the complete linear systems $|\oo_{C_n}(1)|$ one obtains embeddings $$C\subset C_2\subset \ldots\subset C_n\subset \ldots \subset \mathbb P^{g}$$ such that $C=C_n\cap H$ for some hyperplane $H$. By the following Proposition \ref{N1}, the ideal of the ribbon $C_2\subset \PP^g$ is generated by quadrics. Therefore, we can apply Theorem \ref{int} to conclude that $C_2$ is integrable, that is, there exists a $2$-dimensional scheme $X\subset\PP^g$ and a quadric $Q\in |\oo_{\PP^g}(2)|$ such that $C_2=Q\cap X$. It follows from the proof of Theorem \ref{int} that $X$ is the base locus of the system of quadrics containing $C_n$ for every $n\geq 3$, while $Q$ is the only quadric containing $C_2$ but not $C_3$. Since $C_2\subset 2H$ where $2H$ is the first infinitesimal neighbourhood of the hyperplane $H\subset \PP^g$ (which is a split ribbon over $H$ with conormal bundle $\mathcal O_H(-1)$) and $2H$ does not contain $C_3$, then $Q=2H$. Since $C_2$ is non-trivial, then $X$ is not a cone. Since $C=X\cap H$, then $X$ has only one $2$-dimensional component $S$, which is an irreducible surface with at most isolated singularities. This proves that $C$ is extendable. 
\end{proof}
\begin{prop}\label{N1}
Let $C_2\subset \PP^g$ be an embedded nondegenerate ribbon over a canonical curve $C\subset \PP^{g-1}$ with conormal bundle $\omega_C^\vee$. If $\mathrm{Cliff}(C)\geq 2$, then the ideal $I_{C_2/\PP^g}$ is generated by quadrics.
\end{prop}
\begin{proof}
The assumption $\mathrm{Cliff}(C)\geq 2$ ensures that the canonical curve $C\subset \PP^{g-1}$ is projectively normal and its ideal is generated by quadrics. The statement we want to prove is equivalent to the vanishings $K_{1,q}(C_2,\oc2(1))=0$ for all $q\geq 2$. 

\vspace{0.2cm}\noindent
We proceed as in the proof of \cite[Prop. (3.b.7)]{Gr}. For every $q\geq 0$, we consider the following commutative diagram:
\begin{equation*}
\xymatrix{
0\ar[r]&\oo_{\PP^g}(q-1)\ar[r]\ar[d]&\oo_{\PP^g}(q)\ar[r]\ar[d]& \oo_{\PP^{g-1}}(q)\ar[r]\ar[d]&0\\
0\ar[r]&\omega_C^{\otimes (q-1)}\ar[r]&\oc2(q)\ar[r]&\omega_C^{\otimes q}\ar[r]&0;\\
}
\end{equation*}
since $C\subset \PP^{g-1}$ is projectively normal, the bottom short exact sequence
is exact on the global sections for every $q\geq 1$ (for $q=0$ exactness is immediate). Having set $$D:=\bigoplus_{q\geq 0}H^0(C,\omega_C^{\otimes (q-1)}),\,\,\,E:=\bigoplus_{q\geq 0}H^0(C_2,\oc2(q)),\,\,\, F:=\bigoplus_{q\geq 0}H^0(C,\omega_C^{\otimes q})$$ and $V:=H^0(C_2, \oc2(1))$,  we thus have a short exact sequence of graded $S(V)$ modules:
$$
0\longrightarrow D\longrightarrow E\longrightarrow F\longrightarrow 0.
$$
By \cite[Cor. (1.d.4)]{Gr} we get a long exact sequence in cohomology
\begin{multline}\label{long}
\cdots\stackrel{d_{p+1,q-1}}{\longrightarrow} K_{p,q}(D,V)\stackrel{\cdot s}{\longrightarrow} K_{p,q}( E,V)\longrightarrow K_{p,q}(F,V)\stackrel{d_{p,q}}{\longrightarrow}  K_{p-1,q+1}(D,V)\longrightarrow\cdots,
\end{multline}
where $s$ is the section of the hyperplane in $\PP^g$ containing $C$.
By definition, $K_{p,q}(E,V)=K_{p,q}(C_2,\oc2(1))$, while the isomorphism $\bigwedge^pH^0(C_2, \oc2(1))\simeq \bigwedge^pH^0(C, \omega_C)\oplus \bigwedge^{p-1}H^0(C, \omega_C)$ for $p\geq 1$ implies that $$K_{p,q}(F,V)=K_{p,q}(C,\omega_C)\oplus K_{p-1,q}(C,\omega_C),\,\,\,K_{p,q}(D,V)=K_{p,q-1}(C,\omega_C)\oplus K_{p-1,q-1}(C,\omega_C).$$ Since $K_{-1,q}(C,\omega_C)=0$ by definition, we can rewrite \eqref{long} in the case $p=1$ as 
\begin{multline}\label{long1}
\cdots\stackrel{d_{2,q-1}}{\longrightarrow} K_{1,q-1}(C,\omega_C)\oplus K_{0,q-1}(C,\omega_C)\stackrel{\cdot s}{\longrightarrow} K_{1,q}(C_2,\oc2(1))\\\longrightarrow K_{1,q}(C,\omega_C)\oplus K_{0,q}(C,\omega_C)\stackrel{d_{1,q}}{\longrightarrow} K_{0,q}(C,\omega_C)\longrightarrow \cdots.
\end{multline}
Note that for every $q\geq 2$ one has $K_{0,q-1}(C,\omega_C)=K_{0,q}(C,\omega_C)=0$ as $C$ is projectively normal and $K_{1,q}(C,\omega_C)=0$ since the ideal of $C$ is generated by quadrics, which also implies $K_{1,q-1}(C,\omega_C)=0$ if $q>2$. Therefore, the vanishing $K_{1,q}(C_2,\oc2(1))=0$ follows trivially for $q>2$, while for $q=2$ we still need to show that the map \begin{equation}\label{s}K_{1,1}(C,\omega_C)\stackrel{\cdot s}{\longrightarrow} K_{1,2}(C_2,\oc2(1))\end{equation} is zero. Since $K_{1,1}(C,\omega_C)$ coincides with the space of quadrics containing $C$ in $\PP^{g-1}$, we consider the following commutative diagram:
\begin{equation*}\label{tin}
\xymatrix{
&0\ar[d]&0\ar[d]&&\\
0\ar[r]&I_{C/\PP^g}(1)\ar[r]\ar[d]&\mathcal O_{\PP^g}(1)\ar[r]\ar[d]&\omega_C\ar[r]\ar@{=}[d]&0\\
0\ar[r]&I_{C_2/\PP^g}(2)\ar[r]\ar[d]&I_{C/\PP^g}(2)\ar[r]\ar[d]&\omega_C\ar[r]&0;\\
&I_{C/\PP^{g-1}}(2)\ar@{=}[r]\ar[d]&I_{C/\PP^{g-1}}(2)\ar[d]&&\\
&0&0&&
}
\end{equation*}
taking cohomology of the left-hand vertical sequence shows that every quadric containing $C$ in $\PP^{g-1}$ extends to a quadric in $\PP^g$ that contains $C_2$. Recalling that $K_{1,2}(C_2,\oc2(1))$ parametrizes cubics in $\mathbb P^g$ that contain $C_2$ and are not linear multiples of quadrics, one concludes that the map \eqref{s} is zero.  
\end{proof}

\section{Prym-Gaussian maps of curves on abelian and Nikulin surfaces}\label{quattro}
Condition (i) of Theorem \ref{int} also holds for a ribbon $C_2$ over a smooth curve $C$ with conormal bundle $\omega_C^\vee$ admitting a closed immersion $$f_2:C_2\hookrightarrow \mathbb P^{g-2}$$ that extends a Prym-canonical embedding $f:C\hookrightarrow \mathbb P^{g-2}=\mathbb P(H^0(\omega_C\otimes \eta)^\vee)$. The following result gives a necessary condition for the existence of such an embedded ribbon.
\begin{prop}\label{quadnorm}
 Let $f:C\hookrightarrow \mathbb P^{g-2}=\mathbb P(H^0(\omega_C\otimes \eta)^\vee)$ be a Prym-canonical embedding of a smooth curve $C$ of genus $g\geq 5$. Assume that $C\subset \PP^{g-2}$ is quadratically normal. Then, there exists a ribbon $C_2$ over $C$ with conormal bundle $\omega_C^\vee$, together with a morphism $f_2:C_2\rightarrow \mathbb P^{g-2}$ that extends $f$ and is not the composition of a retraction from $C_2$ onto $C$ with $f$, if and only if  the Prym-Gaussian map $\nu_{\omega\otimes \eta}$ is not surjective. 
\end{prop}
\begin{proof}
By \cite[Prop. 2.1]{G} (cf. also Remark \ref{gome}), the existence of a pair $(C_2,f_2)$ as in the statement is equivalent to that of a nonzero global section of the bundle $N_{C/\PP^{g-2}}\otimes \omega_C^\vee$. By short exact sequence \eqref{capita1} along with Serre duality, in order to conclude that $\nu_{\omega_C\otimes \eta}$ is not surjective  it is enough to show that $H^1(\Omega^1_{\PP^{g-2}}|_C\otimes \omega_C^{\otimes 2} )= 0$.
We recall that $\Omega^1_{\mathbb P^{g-2}}|_C\otimes \omega_C^{\otimes 2}$ sits in the following short exact sequence
$$
0\longrightarrow \Omega^1_{\mathbb P^{g-2}}|_C\otimes \omega_C^{\otimes 2}\longrightarrow H^0(C,\omega_C\otimes\eta)\otimes \omega_C\otimes\eta\stackrel{\mu}{\longrightarrow} \omega_C^{\otimes 2}\longrightarrow 0,$$
obtained from the dual of the Euler sequence. Since $\omega_C\otimes \eta$  is non-special, the vanishing $H^1(\Omega^1_{\PP^{g-2}}|_C\otimes \omega_C^{\otimes 2} )= 0$ is equivalent to the surjectivety of the multiplication map $$\mu_{\omega_C\otimes \eta}:H^0(C,\omega_C\otimes\eta)\otimes H^0(C,\omega_C\otimes\eta)\longrightarrow H^0(C,\omega_C^{\otimes 2}),$$
that is, to the quadratic normality of $C\subset \mathbb P^{g-2}$.
\end{proof}
\vspace{0.2cm}\noindent
Given a ribbon $C_2$ as in Proposition \ref{quadnorm}, and assuming that the morphism $f_2$ is a closed immersion, it is natural to ask whether $C_2\subset\PP^{g-2}$ is integrable, so that the Prym canonical curve $C\subset \mathbb P^{g-2}$ lies on a surface $X$ and the ribbon $C_2$ is cut out on $X$ by a quadric. Proposition \ref{ideal} gives equivalent conditions for the existence, for every $n$, of closed immersions $f_n:C_n\hookrightarrow \mathbb P^{g-2}$ extending $f_2$, where $C_n$ is a multiple curve of multiplicity $n$. If these conditions hold, Theorem \ref{int} implies that $C_2$ is integrable, provided that its ideal is generated by quadrics. However, this last assumption does not always hold. We exhibit two classes of Prym-canonical curves for which the Prym-Gaussian map fails to be surjective. Curves in the first class lie on abelian surfaces, while those in the second lie on Nikulin surfaces. We will show that the two cases differ in whether the first infinitesimal neighbourhood $C_2$ of the curve in the surface is cut out by quadrics.

\begin{ex}\label{abelian} Let \((S,H)\) be a polarized abelian surface of genus \(g\), and choose a $2$-torsion point $x\in S[2]$ such that $H\not\simeq t_x^*H$. For any smooth curve \(C\in t_x^*|H|\), the restriction \[H|_C\simeq\omega_C\otimes\eta,\qquad \text{where }\eta:=H\otimes (t_x^*H)^\vee|_C,\] is a Prym-canonical line bundle. If \(H\) is very ample, its complete linear system embeds \(S\) into \(\mathbb P^{g-2}=\mathbb P(H^0(S,H)^\vee)\), and the restriction of this embedding to \(C\) is Prym-canonical.
\end{ex}
 
\begin{ex}\label{nikulin} Let $(S,M,L)$ be a Nikulin surface of genus $g$, that is, $(S,L)$ is a genus $g$ polarized $K3$ surface and $M\in \mathrm{Pic}(S)$ satisfies $M^2=-4$, $M\cdot L=0$ and $2M\sim N_1+\cdots+N_8$, where $N_1,\ldots, N_8$ are $8$ disjoint ($-2$)-curves. Assume that the line bundle \(H:=L-M\) is very ample, so that it defines an embedding $\phi:S\hookrightarrow\mathbb P^{g-2}=\mathbb P\bigl(H^0(S,H)^\vee\bigr)$. For every smooth irreducible curve \(C\in|L|\), the restriction
\[
H|_C\simeq\omega_C\otimes\eta,
\qquad \text{where }\eta:=\mathcal O_C(-M),
\]
 is Prym-canonical. Hence, $\phi$ restricts to a Prym-canonical embedding of $C$.
\end{ex}
\begin{thm}\label{abenik}
Let $(C,\eta)$ be a smooth Prym curve of genus $g\geq 5$ and assume that the Prym-canonical curve $C\subset \mathbb P^{g-2}=\PP(H^0(C,\omega_C\otimes \eta)^\vee)$ lies on a smooth surface $S\subset \PP^{g-2}=\PP(H^0(S,H)^\vee)$, with $H|_C=\omega_C\otimes \eta$, and such that:
\begin{enumerate}[(i)]
\item either $S$ is an abelian surface and $C \in t_x^*|H|$ for some $2$-torsion point $x\in S[2]$ such that $H\not\simeq t_x^*H$ (as in Example \ref{abelian}),
\item or $(S,M,L)$ is a Nikulin surface of genus $g$, with $H:=L-M$ and $C\in |L|$ (as in Example \ref{nikulin}).
\end{enumerate}
In the Nikulin case, assume that $H(-M)$ has no fixed components. Then, the Prym-Gaussian map $\nu_{\omega_C\otimes \eta}$ is not surjective.
\end{thm}
\begin{proof}
We can assume $g\geq 12$ because for $g\leq 11$ the map $\nu_{\omega_C\otimes \eta}$ is never surjective for dimensional reasons. The Cartier divisor $C_2:=2C\subset S$ defines a ribbon over $C$ with conormal bundle isomorhic to $\mathcal O_S(-C)\simeq \omega_C^\vee$. Since $S$ is embedded in $\PP^{g-2}$, then the same holds for $C_2$. Proposition \ref{quadnorm} then implies that $\nu_{\omega_C\otimes \eta}$ is not surjective, if $C\subset \PP^{g-2}$ is quadratically normal. First of all, we stress that the surface $S\subset \PP^{g-2}$ is projectively normal. Indeed, this follows from \cite[Thm. 6.1]{SD} in the Nikulin case. In the abelian case, since $H$ is very ample, then the intersection product $H\cdot J$ is greater or equal than $3$ for every elliptic curve $J\subset S$, and thus the projective normality of $S$ follows from \cite[Thm. 1.1]{KL}. Therefore, in order to conclude that $C$ is quadratically normal, it is enough to show that the restriction map $$H^0(S,H^{\otimes 2})\to H^0(C,\omega_C^{\otimes 2})$$ is surjective. This follows if one verifies that \begin{equation}\label{van}H^1(S, H^{\otimes 2}(-C))=0.\end{equation} In the abelian case this vanishing holds true because $H^{\otimes 2}(-C)\simeq t_x^* H$, which is ample. In the Nikulin case, the vanishing \eqref{van} follows from \cite[Prop.2.6]{SD} applied to the line bundle $H^{\otimes 2}(-C)\simeq H(-M)\simeq L(-N_1-\cdots-N_8)$, which has no base components by assumption. 
\end{proof}
\begin{rem}
In the Nikulin case, the assumption that the $H(-M)$ has no fixed components is satisfied if $(S,M,L)$ is a general Nikulin surface of genus $g\geq 9$ by \cite[Prop. 2.4]{Ve}.
\end{rem}
\begin{rem}
An alternative proof of Theorem \ref{abenik} can be obtained proceeding along the lines of the proof by Beauville and Mérindol of the non-surjectivity of the Wahl map for curves on $K3$ surfaces (cf. \cite{BM}).
\end{rem}
\vspace{0.2cm}\noindent
We now consider the space of quadrics containing the non-reduced subschemes $C_n:=nC\subset S$ for $n\geq 2$, looking at the short exact sequences
$$
0\longrightarrow I_{S/\PP^{g-2}}(2)\longrightarrow I_{C_n/\PP^{g-2}}(2)\longrightarrow \mathcal O_S(2)(-nC)\longrightarrow 0.$$
In the abelian case (Example \ref{abelian}), if $S\subset \mathbb P^{g-2}$ is quadratically normal, the isomorphism $\mathcal O_S(C_2)\simeq \mathcal O_S(2)$ yields the existence of a quadric $Q\in |\oo_{\PP^{g-2}}(2)|$ such that $C_2=S\cap Q$. Furthermore, for every $n\geq 3$, the linear systems of quadrics containing \(S\) and \(C_n\) coincide, that is, $|I_S(2)|= |I_{C_n}(2)|$ . Hence, if $S$ is cut out by quadrics, it can be recovered as the base locus of $|I_{C_3}(2)|$.

\vspace{0.2cm}\noindent
On the other hand, if $S$ is a Nikulin surface (Example \ref{nikulin}), then the line bundle $$O_S(2)(-2C)\simeq H^{\otimes 2}(-2C)\simeq \oo_S(-N_1-\cdots-N_8)$$ is not effective and one obtains $|I_S(2)|= |I_{C_n}(2)|$ for every $n\geq 2$. In particular, the ideal of the ribbon $C_2$ in $\mathbb P^{g-2}$ is not generated by quadrics. If $S$ is cut out by quadrics, then it coincides with the base locus of $|I_{C_2}(2)|$.
\color{black}

\end{document}